\documentclass[11pt,a4paper]{article}
\usepackage[margin=26mm,top=23mm,bottom=25mm]{geometry}
\usepackage{fontspec}
\usepackage{amsmath,amsthm,mathtools}
\usepackage{unicode-math}
\usepackage{polyglossia}
\setdefaultlanguage{english}
\usepackage{graphicx}
\usepackage[font=small,labelfont=bf]{caption}
\usepackage{xcolor}\usepackage[unicode,colorlinks=true,linkcolor=black,citecolor=black,urlcolor=blue!45!black]{hyperref}
\usepackage{microtype}
\usepackage{enumitem}
\setlist[enumerate]{leftmargin=*,itemsep=2pt,topsep=3pt}
\allowdisplaybreaks[2]
\newcommand{\D}{\mathbb D}
\newcommand{\R}{\mathbb R}
\newcommand{\C}{\mathbb C}
\newcommand{\U}{\mathcal U}
\newcommand{\T}{\mathcal T}
\newcommand{\Rea}{\operatorname{Re}}
\newcommand{\Ima}{\operatorname{Im}}
\newcommand{\degp}{\operatorname{deg}}
\newtheorem{theorem}{Theorem}
\newtheorem{lemma}{Lemma}
\newtheorem{proposition}{Proposition}
\theoremstyle{definition}
\newtheorem{definition}{Definition}

\title{\vspace{-1em}The Koebe radius for univalent polynomials\\with real and complex coefficients}
\author{Daniil Gushchin}
\date{}
\begin{document}
\maketitle
\vspace{-2em}
\begin{abstract}
We establish the sharp Koebe radius $1/(4\cos^2(\pi/(N+2)))$ for normalized univalent polynomials of degree at most $N$ with real coefficients. The same formula holds for the larger class of normalized typically real polynomials. For complex coefficients, we prove the strict inequality $r_{N,\C}<r_{N,\R}$ for every $N\ge3$. The first part represents polynomial values on a suitable contour in terms of the spectrum of a real symmetric tridiagonal matrix. The second constructs a complex perturbation of a known real extremal polynomial and establishes preservation of univalence by analyzing its boundary arcs. All estimates are analytic.
\end{abstract}
\section{Statement of the problem and main results}
Let $\D=\{z\in\C:|z|<1\}$. The classical Koebe theorem states that the image of $\D$ under every univalent holomorphic map $f$ normalized by $f(0)=0$, $f'(0)=1$ contains the disk $\frac14\D$. Restricting the polynomial degree can increase the guaranteed covering radius. We seek its exact value for real coefficients and ask whether it changes when complex coefficients are allowed.
\begin{definition}
For $N\ge1$ and $K\in\{\R,\C\}$, let $\U_{N,K}$ be the class of polynomials
\[
 p(z)=\sum_{j=1}^N a_jz^j,\qquad a_1=1,\quad a_j\in K,
\]
univalent in $\D$. For any normalized polynomial define its covering radius $\rho(p)$ and the radius of the class $r_{N,K}$ by
\[
 \rho(p)=\sup\{r>0:r\D\subset p(\D)\},\qquad r_{N,K}=\inf_{p\in\U_{N,K}}\rho(p).
\]
\end{definition}
In other words, $r_{N,K}$ is the radius of the largest open disk centered at the origin contained in the image of every polynomial in the class. Since $\U_{N,\R}\subset\U_{N,\C}$, we always have $r_{N,\C}\le r_{N,\R}$. The main task is to prove strictness and determine the right-hand side.
\begin{theorem}\label{thm:main}
Put $c_m=(4\cos^2(\pi/m))^{-1}$ for $m\ge3$. For every $N\ge3$,
\[
 r_{N,\R}=c_{N+2},\qquad r_{N,\C}<r_{N,\R}.
\]
For $N=1$ both radii equal $1$, and for $N=2$ both equal $1/2$. The results remain valid when the degree is required to be exactly $N$.
\end{theorem}
\begin{definition}\label{def:tr}
A polynomial $p$ is called typically real in $\D$ if it takes real values on $(-1,1)$ and
\[
 \Ima p(z)\,\Ima z>0\qquad(z\in\D\setminus\R).
\]
Let $\T_N$ denote the class of such polynomials normalized by $p(0)=0$, $p'(0)=1$ and of degree at most $N$. Put $r_{N,\mathrm{TR}}=\inf_{p\in\T_N}\rho(p)$.
\end{definition}
\begin{theorem}\label{thm:tr}
For every $N\ge1$,
\[
 r_{N,\mathrm{TR}}=r_{N,\R}=\frac{1}{4\cos^2(\pi/(N+2))}.
\]
The equality also holds for polynomials of degree exactly $N$.
\end{theorem}
\paragraph{Previous results.}
In \cite[formula~(3.3), Theorem~5.1]{dds}, the authors conjectured $r_{N,\C}=r_{N,\R}=c_{N+2}$ and proved the equality $r_{3,\R}=c_5$. For sharpness we use the known extremal polynomial $P_N$ from \cite{extremal}, which is univalent in $\D$ and satisfies $P_N(-1)=-c_{N+2}$. Historically, this family goes back to the work of Brandt and Dimitrov \cite{brandt,dimitrov}; see also the discussion in \cite{dillies}. For the typically real class, \cite[Corollary~3]{family} gives an upper bound on the radius and coverage of the real interval $(-c_{N+2},c_{N+2})$; here we establish coverage of the entire disk. In November 2026, Solyanik \cite{solyanik} determined the exact complex radius for cubics: $r_{3,\C}^2$ is the unique real root of $27q^3-54q^2+63q-8=0$. The present work proves strict inequality of the radii for all $N\ge3$, without claiming to determine the exact value of $r_{N,\C}$ in general.
\paragraph{Outline of the proof.}
\begin{enumerate}
\item Section~\ref{sec:real} constructs a contour $\Gamma$ inside the closed unit disk. On it, values of any typically real polynomial of degree at most $N$ ($N\ge4$) are represented as convex combinations of simple fractions. A geometric estimate on each fraction gives $|p(z)|\ge c_{N+2}$ on $\Gamma$, and Rouché's theorem yields the covering result.
\item Section~\ref{sec:small} deals with small degrees and sharpness, completing Theorem~\ref{thm:tr} and the real part of Theorem~\ref{thm:main}.
\item Sections~\ref{sec:geometry}--\ref{sec:perturb} analyze the boundary geometry of $P_N(\D)$ and construct a small complex perturbation. It preserves univalence and, after normalization, decreases the modulus of the value at $-1$.
\end{enumerate}
\section{Lower bound for real coefficients}\label{sec:real}
\subsection{Reduction to a nonnegative polynomial}
A univalent polynomial with real coefficients is typically real. Indeed, $p(\bar z)=\overline{p(z)}$. If $p(z)$ were real at a nonreal point $z\in\D$, then $p(z)=p(\bar z)$ with $z\ne\bar z$, a contradiction. Thus $\Ima p$ has a constant nonzero sign in the upper half-disk. The sign is positive near the origin because $p(iy)=iy+O(y^2)$ as $y\downarrow0$. Hence $\U_{N,\R}\subset\T_N$. Conversely, typical reality does not imply univalence.
We will need only typical reality. Introduce the Chebyshev polynomials of the second kind in the variable $v$, with a convenient normalization:
\begin{equation}\label{eq:cheb}
 e_j(v)=U_j(v/2),\quad e_{-1}=0,\quad e_0=1,\quad e_{j+1}=ve_j-e_{j-1}.
\end{equation}
In particular, $e_1=v$, $e_2=v^2-1$. The polynomial $e_j$ has degree $j$ and leading coefficient $1$, so $e_0,\ldots,e_d$ form a basis for polynomials of degree at most $d$. For $0<t<\pi$ the identity
\[
 e_j(2\cos t)=\frac{\sin((j+1)t)}{\sin t}
\]
allows us to express the imaginary part of $p(e^{it})$ through an algebraic polynomial.
\begin{lemma}[Boundary criterion]\label{lem:H}
Let $p(z)=\sum_{j=1}^N a_jz^j$, $a_1=1$, $a_j\in\R$. Then $p\in\T_N$ if and only if
\begin{equation}\label{eq:H}
 H(v):=\sum_{j=1}^N a_je_{j-1}(v)\ge0\qquad(-2\le v\le2).
\end{equation}
\end{lemma}
\begin{proof}
By the definition of $e_j$, we have $\Ima p(e^{it})=\sin t\,H(2\cos t)$. If $p$ is typically real, radial limits from the upper half-disk give $\Ima p(e^{it})\ge0$ for $0<t<\pi$. Since $\sin t>0$, this yields $H\ge0$ on $(-2,2)$, and by continuity on $[-2,2]$.
Conversely, $H\ge0$ implies that the harmonic function $\Ima p$ is nonnegative on the upper semicircle and zero on the diameter. The minimum principle gives nonnegativity in the upper half-disk. The strong minimum principle and $p'(0)=1$ give strict positivity inside. Reflection across the real axis completes the proof.
\end{proof}
Thus the geometric condition of typical reality reduces to the nonnegativity of a real polynomial of degree at most $N-1$. We will use this condition in a spectral formula.
\subsection{Choice of contour and geometric estimate}
A modulus bound on the entire unit circle is not available for typically real polynomials in general: for example, $p(z)=z+z^3$ is typically real by Lemma~\ref{lem:H}, but $p(i)=0$. We therefore seek a different closed contour surrounding the origin on which the required lower bound holds.
Assume $N\ge4$ and put
\begin{equation}\label{eq:constants}
 c=\cos\frac{2\pi}{N+2},\qquad a=1-c,\qquad k=1+c,\qquad c_{N+2}=\frac1{2k}.
\end{equation}
Here $1/2\le c<1$ and $a+k=2$. Introduce $x=\Rea z$ and $\xi=z+z^{-1}$ (for $z\ne0$). Consider the interval $I_x=[ax-k,ax+k]$. We will show that on a suitable contour $p(z)$ is a convex combination of numbers $(\xi-v)^{-1}$ with $v\in I_x$. It therefore suffices to choose the contour so that these numbers lie in one half-plane at distance $1/(2k)$ from the origin. The next lemma implements this idea.
\begin{lemma}[The contour]\label{lem:contour}
The curve
\begin{equation}\label{eq:contour}
 \Gamma=\{z:0<|z|\le1,\ |z+z^{-1}-a\Rea z|=k\}
\end{equation}
is simple, closed, surrounds the origin, and meets $\partial\D$ only at $\pm1$. For $z\in\Gamma\setminus\{\pm1\}$ and $v\in I_x$,
\begin{equation}\label{eq:halfplane}
 2\Rea\frac{\xi-ax}{\xi-v}=1+\frac{k^2-(v-ax)^2}{|\xi-v|^2}\ge1.
\end{equation}
\end{lemma}
\begin{proof}
Write $z=re^{it}$, where $0<r\le1$. Then
\[
 |\xi-ax|^2=(r^{-1}+cr)^2\cos^2 t+(r^{-1}-r)^2\sin^2 t.
\]
For fixed $t$, both functions $r^{-1}+cr$ and $r^{-1}-r$ are nonnegative and strictly decreasing on $(0,1]$. The right-hand side decreases strictly from $+\infty$ to $k^2\cos^2 t\le k^2$. Thus each ray contains exactly one point $r(t)e^{it}$ of $\Gamma$. The radius $r(t)$ is continuous in $t$ (by continuity and strict monotonicity of the equation), positive, and equal to $1$ only when $t\in\pi\mathbb Z$. This proves simplicity, closedness, and the other geometric properties.
At all other points of the contour, $\Ima\xi=(1-|z|^{-2})\Ima z\ne0$. Hence $\xi-v\ne0$ for real $v$. Setting $A=\xi-ax$, $b=v-ax$, we obtain
\[
 2\Rea\frac{A}{A-b}=\frac{2|A|^2-2b\Rea A}{|A-b|^2}
 =1+\frac{|A|^2-b^2}{|A-b|^2}.
\]
Now $|A|=k$ by the definition of the contour and $|b|\le k$ by the definition of $I_x$. This gives \eqref{eq:halfplane}.
\end{proof}
\begin{figure}[htbp]
 \centering\includegraphics[width=.61\linewidth]{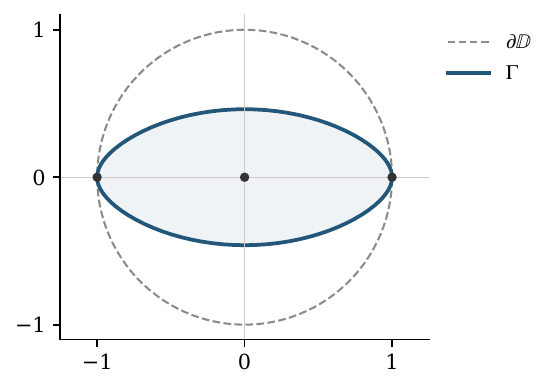}
 \caption{The contour $\Gamma$ for $N=6$. It lies inside the unit disk except for the points $\pm1$. The numerical plot is for illustration only.}
\end{figure}
To see the meaning of \eqref{eq:halfplane}, write $\omega=(\xi-ax)/k$, so that $|\omega|=1$. The inequality says that $\Rea(\omega/(\xi-v))\ge1/(2k)$. If we can represent $p(z)$ as $\sum_i\alpha_i/(\xi-v_i)$ with $\alpha_i\ge0$, $\sum_i\alpha_i=1$, and $v_i\in I_x$, then immediately $|p(z)|\ge\Rea(\omega p(z))\ge1/(2k)$. We now construct precisely this representation.
\subsection{Two identities for a linear functional}
Fix $z\in\Gamma\setminus\{\pm1\}$ and put $q=|z|^2$, $d=1-q>0$. Define a complex-linear functional $L$ on polynomials in $v$ by specifying its values on the basis \eqref{eq:cheb}:
\begin{equation}\label{eq:L}
 L(e_j)=s_j:=\frac{z^{j+1}-\bar z^{j+1}}{z-\bar z}\quad(j\ge0),\qquad s_{-1}=0.
\end{equation}
Thus if $F=\sum_j f_je_j$, then $L(F)=\sum_j f_js_j$. All $s_j$ are real. The definition immediately gives $s_0=1$, $s_1=2x$, and
\begin{equation}\label{eq:s}
 s_{j+1}=2xs_j-qs_{j-1},\qquad s_j-\bar z s_{j-1}=z^j\quad(j\ge0).
\end{equation}
The first identity uses the fact that $z$ and $\bar z$ are roots of $u^2-2xu+q=0$. Below, $|\xi-v|^2$ denotes the polynomial $(\xi-v)(\bar\xi-v)$ in $v$.
\begin{lemma}[Two identities]\label{lem:identities}
For the polynomial $H$ in \eqref{eq:H},
\begin{equation}\label{eq:identities}
 L((\bar\xi-v)H)=\frac d q p(z),\qquad L(|\xi-v|^2H)=\frac d q.
\end{equation}
\end{lemma}
\begin{proof}
First compute the values of $L$ on the basis polynomials. Using $ve_j=e_{j+1}+e_{j-1}$, \eqref{eq:s}, and the identity $\bar\xi-2x=1/\bar z-z=dz/q$, we obtain
\begin{align*}
 L((\bar\xi-v)e_j)&=\bar\xi s_j-s_{j+1}-s_{j-1}\\
 &=(\bar\xi-2x)s_j-ds_{j-1}\\
 &=\frac{dz}{q}(s_j-\bar z s_{j-1})=\frac d q z^{j+1}.
\end{align*}
Summing with the coefficients $a_j$ in the definition of $H$ gives the first identity. For the second, when $j\ge1$ we have
\[
 L(|\xi-v|^2e_j)=\frac d q(\xi z^{j+1}-z^{j+2}-z^j)=0.
\]
For $j=0$, the term $e_{-1}$ is absent, so $L(|\xi-v|^2e_0)=\frac d q(\xi z-z^2)=d/q$. Since $a_1=1$, this proves the second identity.
\end{proof}
The first identity expresses $p(z)$ through $L$; the second will normalize the weights in the convex combination. It remains to express $L$ as a finite sum of evaluations at real points.
\subsection{Finite matrix representation}
Put $n=\lceil N/2\rceil$, $\nu=2n-N\in\{0,1\}$. Thus $\nu=0$ for even $N$ and $\nu=1$ for odd $N$. Consider the real symmetric matrix $T$ of size $(n+1)\times(n+1)$, indexed from $0$ to $n$:
\begin{equation}\label{eq:T}
 T=\begin{pmatrix}
 2x&\sqrt d&0&\cdots&0\\
 \sqrt d&0&1&\ddots&\vdots\\
 0&1&\ddots&\ddots&0\\
 \vdots&\ddots&\ddots&0&1\\
 0&\cdots&0&1&\nu x
 \end{pmatrix}.
\end{equation}
More precisely, $T_{00}=2x$, $T_{nn}=\nu x$, $T_{01}=T_{10}=\sqrt d$, $T_{j,j+1}=T_{j+1,j}=1$ for $1\le j<n$, and all other entries vanish. The last diagonal entry does not affect the required moments when $N$ is odd; its choice is needed for the spectral bound.
\begin{lemma}[A finite formula for $L$]\label{lem:matrix}
For every polynomial $F$ of degree at most $N+1$,
\begin{equation}\label{eq:matrix}
 L(F)=(F(T))_{00}.
\end{equation}
\end{lemma}
\begin{proof}
Introduce a new basis of polynomials:
\[
 B_0=1,\qquad B_1=\frac{e_1-2x}{\sqrt d},\qquad
 B_j=\frac{e_j-2xe_{j-1}+qe_{j-2}}{\sqrt d}\quad(j\ge2).
\]
By \eqref{eq:s}, $L(B_0)=1$ and $L(B_j)=0$ for $j\ge1$. Thus $L(F)$ is the coefficient of $B_0$ in the expansion of $F$ in this basis.
Substituting the definitions and the recurrence \eqref{eq:cheb} gives the multiplication rules for the variable $v$:
\begin{align*}
 vB_0&=2xB_0+\sqrt d\,B_1,\\
 vB_1&=\sqrt d\,B_0+B_2,\\
 vB_j&=B_{j-1}+B_{j+1}\qquad(j\ge2).
\end{align*}
For example, the second rule follows from $vB_1=(e_2+e_0-2xe_1)/\sqrt d=B_2+(1-q)e_0/\sqrt d$. Thus the infinite matrix of multiplication by $v$ is tridiagonal: its first entries agree with \eqref{eq:T}, followed by ones on adjacent diagonals and zeros on the main diagonal. Denote this matrix by $A$.
First consider $F(v)=v^\ell$. Repeatedly applying the multiplication rules to $B_0$ gives $L(v^\ell)=(A^\ell)_{00}$. This expression is finite: at each multiplication the index changes by at most one, so only finitely many entries contribute. Explicitly,
\[
 (A^\ell)_{00}=\sum_{i_0=i_\ell=0} A_{i_0i_1}A_{i_1i_2}\cdots A_{i_{\ell-1}i_\ell}.
\]
A summand can be nonzero only for an index sequence (path) with steps $0,\pm1$. A path from $0$ to $0$ that visits index $n+1$ requires at least $2n+2$ steps. A path using the diagonal entry at index $n$ requires at least $2n+1$ steps. If $N=2n$, then $N+1=2n+1$, but $T_{nn}=0=A_{nn}$. If $N=2n-1$, then $N+1=2n$ and $T_{nn}$ is never used.
Hence for $\ell\le N+1$, replacing $A$ by the finite matrix $T$ does not change the corner entry of its power. Linearity gives \eqref{eq:matrix} for every $F$ of the required degree.
\end{proof}
\subsection{Bounds on the eigenvalues}
To apply Lemma~\ref{lem:contour}, we need to show that all eigenvalues of $T$ lie in the specific interval $I_x$, not merely that they are real. For a symmetric matrix, this is equivalent to two quadratic form inequalities. Below, $S\succeq0$ means $b^TSb\ge0$ for all real vectors $b$.
\begin{lemma}[Spectral bounds]\label{lem:spectrum}
All eigenvalues of $T$ lie in the interval
\[
 [ax-k,ax+k]\subset[-2,2].
\]
\end{lemma}
\begin{proof}
First prove $(k+ax)I-T\succeq0$. The contour equation and $\Ima(z)^2=q-x^2$ imply
\begin{align*}
 k^2q^2&=x^2(1+cq)^2+(q-x^2)d^2\\
 &=qd^2+qk(2-aq)x^2.
\end{align*}
Dividing by $q$ and substituting the resulting expression for $x^2$ gives
\begin{equation}\label{eq:det}
 \frac{k(1-x^2)}2-d=\frac{(2c-1)d^2}{2(2-aq)}\ge0.
\end{equation}
Here the denominator is positive and $c\ge1/2$ for $N\ge4$. Consider the auxiliary matrix
\[
 M=\begin{pmatrix} k(1-x)&-\sqrt d\\-\sqrt d&(1+x)/2\end{pmatrix}.
\]
Both diagonal entries are nonnegative, and the determinant is the left-hand side of \eqref{eq:det}. Thus $M\succeq0$. Embed $M$ in the block with indices $0,1$ of an $(n+1)\times(n+1)$ matrix, filling the remaining entries with zeros. Then
\begin{equation}\label{eq:decomp}
 (k+ax)I-T=\begin{pmatrix}M&0\\0&0\end{pmatrix}
 +\begin{pmatrix}0&0\\0&D(x)\end{pmatrix},
\end{equation}
where the first matrix contains $M$ on indices $0,1$, and the second contains $D(x)$ on indices $1,\ldots,n$. Indeed, the corner entry is $k+ax-2x=k(1-x)$, and the adjacent entry is $-\sqrt d$. The remaining block is
\[
 D(x)=(k+ax)I_n-J-\frac{1+x}{2}E_1-\nu x E_n.
\]
Here $J$ has ones on the adjacent diagonals, and $E_j$ has a single nonzero entry $1$ at $(j,j)$ (indices from $1$ to $n$). Since $D(x)$ depends affinely on $x\in[-1,1]$,
\[
 D(x)=\frac{1+x}{2}D(1)+\frac{1-x}{2}D(-1).
\]
It is therefore enough to check the two endpoint matrices. At $x=1$, we have $k+a=2$, so for $b\in\R^n$,
\[
 b^TD(1)b=\sum_{j=1}^{n-1}(b_j-b_{j+1})^2+(1-\nu)b_n^2\ge0.
\]
At $x=-1$, we have $D(-1)=2cI_n-J+\nu E_n$. Put $g_j=\sin(2\pi j/(N+2))$, $j=0,\ldots,n+1$. Then $g_0=0$, $g_j>0$ for $1\le j\le n$, and $g_{n+1}=-\nu g_n$: for even $N$ this is $g_{n+1}=0$, while for odd $N$ the final two arguments are symmetric about $\pi$. The sine addition identity gives $g_{j-1}+g_{j+1}=2cg_j$. Hence
\[
 (J-\nu E_n)g=2cg,\qquad D(-1)g=0.
\]
The positive vector $g$ gives the following sum-of-squares representation:
\begin{equation}\label{eq:squares}
 b^TD(-1)b=\sum_{j=1}^{n-1}g_jg_{j+1}
 \left(\frac{b_j}{g_j}-\frac{b_{j+1}}{g_{j+1}}\right)^2\ge0.
\end{equation}
To verify it, expand the squares: the coefficient of $b_jb_{j+1}$ is $-2$, while that of $b_j^2$ is the sum of neighboring $g$ values divided by $g_j$. The recurrence makes this $2c$ for $j<n$ and $2c+\nu$ for $j=n$. This is precisely the form of $D(-1)$.
Thus $D(x)\succeq0$ and \eqref{eq:decomp} implies $T\preceq(k+ax)I$. For the lower bound, replace $z$ by $-z$; the contour is invariant under this change, $x$ reverses sign, and $d$ remains unchanged. If $S=\operatorname{diag}(1,-1,1,\ldots)$, then
\[
 ST(-x)S=-T(x).
\]
Applying the upper bound to $T(-x)$ and conjugating by $S$ gives $-T(x)\preceq(k-ax)I$, or $T(x)\succeq(ax-k)I$. The inclusion $I_x\subset[-2,2]$ follows from $|x|\le1$ and $a+k=2$.
\end{proof}
\subsection{Covering the disk}
\begin{proposition}\label{prop:cover}
For $N\ge4$ and every $p\in\T_N$, we have $c_{N+2}\D\subset p(\D)$.
\end{proposition}
\begin{proof}
Fix $z\in\Gamma\setminus\{\pm1\}$. By the spectral theorem, there is an orthonormal basis $u_0,\ldots,u_n$ of eigenvectors of $T$ with eigenvalues $v_0,\ldots,v_n$. Lemma~\ref{lem:matrix} means that for every $F$ of degree at most $N+1$,
\[
 L(F)=(F(T))_{00}=\sum_{i=0}^n |u_i(0)|^2F(v_i).
\]
Here $u_i(0)$ denotes the coordinate of the vector $u_i$ with index $0$. Apply the formula to the two polynomials in Lemma~\ref{lem:identities}; their degrees are at most $N+1$ because $\degp H\le N-1$. We obtain
\begin{align*}
 \frac d q p(z)&=\sum_i |u_i(0)|^2(\bar\xi-v_i)H(v_i),\\
 \frac d q&=\sum_i |u_i(0)|^2|\xi-v_i|^2H(v_i).
\end{align*}
Introduce the weights
\[
 \alpha_i=\frac q d|u_i(0)|^2|\xi-v_i|^2H(v_i).
\]
Lemmas~\ref{lem:H} and \ref{lem:spectrum} give $H(v_i)\ge0$, hence $\alpha_i\ge0$. The second identity gives $\sum_i\alpha_i=1$, and the first, using $|\xi-v_i|^2/(\xi-v_i)=\bar\xi-v_i$, gives the required representation
\begin{equation}\label{eq:convex}
 p(z)=\sum_i\frac{\alpha_i}{\xi-v_i},\qquad
 \alpha_i\ge0,\quad\sum_i\alpha_i=1,\quad v_i\in I_x.
\end{equation}
Multiplying \eqref{eq:halfplane} by $\alpha_i$ and summing gives
\[
 2k|p(z)|\ge 2\Rea\big((\xi-ax)p(z)\big)
 \ge\sum_i\alpha_i=1.
\]
Therefore $|p(z)|\ge1/(2k)=c_{N+2}$ on $\Gamma\setminus\{\pm1\}$, and by continuity at $\pm1$ as well.
Now take any $w$ with $|w|<c_{N+2}$. On the whole contour, $|w|<|p(z)|$. By Rouché's theorem, $p$ and $p-w$ have the same number of zeros inside $\Gamma$, counted with multiplicity. The former has at least one zero, $z=0$. Hence some $z$ inside $\Gamma$ satisfies $p(z)=w$. The interior of $\Gamma$ lies in $\D$, so $w\in p(\D)$.
\end{proof}
Note that univalence was not used anywhere in this proof: only nonnegativity of $H$, normalization $a_1=1$, and Rouché's theorem were required.
\section{Small degrees and sharpness of the real bound}\label{sec:small}
\subsection{Why a boundary value gives an upper bound}
We use a simple fact: if a polynomial $p$ is univalent in $\D$, then $p(\partial\D)\cap p(\D)=\varnothing$. Indeed, suppose $p(\zeta)=p(w)$ with $|\zeta|=1$ and $w\in\D$. Since $p(r\zeta)\to p(w)$ as $r\uparrow1$, continuity of the inverse map $p^{-1}$ on the open domain $p(\D)$ would imply $r\zeta\to w$. But $r\zeta\to\zeta\notin\D$. This contradiction shows that $p(\zeta)$ is omitted by the image of the open disk. In particular, $\rho(p)\le |p(\zeta)|$.
For each $N\ge3$, the normalized real polynomial $P_N$ of degree exactly $N$ considered in \cite{extremal} is given, with $h=\pi/(N+2)$, by
\begin{equation}\label{eq:PN}
 P_N(z)=\sum_{j=1}^N\frac{U'_{N-j+1}(\cos h)}{U'_N(\cos h)}U_{j-1}(\cos h)z^j.
\end{equation}
Here the prime denotes differentiation of a Chebyshev polynomial with respect to its argument. The coefficients are positive: $\cos h$ exceeds the largest zero of each $U_j$ for $1\le j\le N$, and the derivative zeros lie between the polynomial zeros. We use univalence of $P_N$ in $\D$ from \cite{extremal}; the identity $P_N(-1)=-c_{N+2}$ also follows from the boundary formula \cite[formula~(3.3)]{dillies}. In particular, $P_N\in\U_{N,\R}\subset\T_N$. By the preceding fact, the value $-c_{N+2}$ is omitted by $P_N(\D)$, and therefore
\begin{equation}\label{eq:upper}
 r_{N,\mathrm{TR}}\le r_{N,\R}\le \rho(P_N)\le c_{N+2}.
\end{equation}
Together with Proposition~\ref{prop:cover}, this already proves Theorem~\ref{thm:tr} for $N\ge4$. To cover all degrees, we prove the lower bounds for $N=1,2,3$ separately.
\subsection{Degrees one and two}
For $N=1$, the only normalized polynomial is $p(z)=z$. Hence $r_{1,\C}=r_{1,\R}=r_{1,\mathrm{TR}}=1=c_3$.
For $N=2$, the polynomial $p(z)=z+bz^2$ with $b\in\C$ is univalent in $\D$ if and only if $|b|\le1/2$. Necessity follows from $p'(z)=1+2bz\ne0$ in $\D$. For sufficiency, note that for $z,w\in\D$, $z\ne w$,
\[
 \frac{p(z)-p(w)}{z-w}=1+b(z+w)\ne0,
\]
because $|b(z+w)|<1$. In the typically real class, $b\in\R$ and the boundary criterion \eqref{eq:H} gives $1+bv\ge0$ for $v\in[-2,2]$, or the same condition $|b|\le1/2$.
On the unit circle, $|p(z)|=|1+bz|\ge1-|b|\ge1/2$. Rouché's theorem on that circle gives $\frac12\D\subset p(\D)$. Finally, $z+z^2/2$ is univalent, has degree exactly two, and omits the value $-1/2$ (the only root of $p(z)=-1/2$ is $-1$). Thus
\[
 r_{2,\C}=r_{2,\R}=r_{2,\mathrm{TR}}=\frac12=c_4.
\]
\subsection{Typically real cubic polynomials}
For $N=3$, the condition $c\ge1/2$ in \eqref{eq:det} fails. We therefore use a direct estimate for cubic polynomials, including those which are not univalent.
\begin{proposition}\label{prop:cubic}
For every $p\in\T_3$,
\[
 c_5\D\subset p(\D),\qquad c_5=\frac{3-\sqrt5}{2}.
\]
\end{proposition}
\begin{proof}
Write $p(z)=z+Az^2+Bz^3$ with $A,B\in\R$. The transformation $p(z)\mapsto-p(-z)$ preserves typical reality and the covering radius, so we may assume $A\ge0$.
\paragraph{Admissible coefficients.}
Substituting $v=2x$ into \eqref{eq:H} gives the condition
\[
 f(x)=1-B+2Ax+4Bx^2\ge0\quad(-1\le x\le1).
\]
For $B\le0$, the minimum is attained at an endpoint, with $f(-1)\le f(1)$. For $B>0$, the vertex has abscissa $-A/(4B)$. If $A\ge4B$, the minimum is $f(-1)=1+3B-2A$; if $A\le4B$, it is $1-B-A^2/(4B)$. The conditions $f(0)\ge0$ and $f(-1)\ge0$ imply $-1/3\le B\le1$. For $0<B\le1/5$, the value $(1+3B)/2$ is at least $4B$; for $B\ge1/5$, the vertex at the maximal admissible $A$ lies in the interval. Thus minimizing $f$ gives
\begin{equation}\label{eq:admiss}
 -\frac13\le B\le1,\qquad 0\le A\le A_{\max}(B)=
 \begin{cases}(1+3B)/2,&-1/3\le B\le1/5,\\
 2\sqrt{B(1-B)},&1/5\le B\le1.
 \end{cases}
\end{equation}
\paragraph{Case $B\le1/3$.}
In this range, the unit circle suffices. The computation of its minimum follows the approach of \cite[Sections~4--5]{dds}; here it is applied to the entire typically real class with $B\le1/3$. For $z=e^{it}$ and $x=\cos t$, expanding the squared modulus gives
\begin{equation}\label{eq:cubicmod}
 |p(e^{it})|^2=(1-B)^2+A^2+2A(1+B)x+4Bx^2.
\end{equation}
Put $M(A,B)=\min_{|z|=1}|p(z)|$. For $B\le0$, the minimum of the right-hand side of \eqref{eq:cubicmod} occurs at $x=-1$; by \eqref{eq:admiss}, $1+B-A>0$, so $M(A,B)=1+B-A$. For $0<B\le1/3$, the vertex lies in $[-1,1]$ if and only if $A\le4B/(1+B)$. Substituting either the vertex or the left endpoint, respectively, gives
\[
 M(A,B)=\begin{cases}
 (1-B)\sqrt{1-A^2/(4B)},&A\le4B/(1+B),\\
 1+B-A,&A\ge4B/(1+B).
 \end{cases}
\]
On the admissible range, both expressions are nonincreasing in $A$ and coincide at the transition. Hence $M(A,B)\ge M(A_{\max}(B),B)$. For $B\le1/5$, this last minimum is $(1-B)/2$. For $B\in[1/5,1/3]$, the transition is determined by $2\sqrt{B(1-B)}=4B/(1+B)$, or
\[
 (1-B)(1+B)^2=4B.
\]
Let $\beta$ be the unique root of this equation in $(1/5,1/3)$: the expression $1-3B-B^2-B^3$ is strictly decreasing and changes sign at the endpoints. Then
\[
 M(A_{\max}(B),B)=\begin{cases}
 (1-B)/2,&-1/3\le B\le1/5,\\
 1+B-2\sqrt{B(1-B)},&1/5\le B\le\beta,\\
 (1-B)\sqrt B,&\beta\le B\le1/3.
 \end{cases}
\]
The first expression is at least $2/5>c_5$. For the second, put $u=2B-1$. By Cauchy--Schwarz,
\[
 1+B-2\sqrt{B(1-B)}=\frac32+\frac u2-\sqrt{1-u^2}
 \ge\frac32-\frac{\sqrt5}2=c_5.
\]
Here we used $u^2+(1-u^2)=1$. The third expression increases up to $B=1/3$, since its derivative is $(1-3B)/(2\sqrt B)$, and agrees with the second at $B=\beta$. It is therefore also at least $c_5$. Thus $|p(z)|\ge c_5$ for $|z|=1$, and Rouché's theorem gives $c_5\D\subset p(\D)$.
\paragraph{Case $1/3\le B\le1$.}
We can no longer bound the modulus on the entire unit circle. Choose a smaller circle on which $Br^2=1/3$, that is, $r=(3B)^{-1/2}\le1$. By \eqref{eq:admiss}, $A^2\le4B(1-B)$. For $z=re^{it}$, $x=\cos t$, completing the square gives
\begin{align*}
 \frac{|p(z)|^2}{r^2}
 &=4Br^2\left(x+\frac{A(1+Br^2)}{4Br}\right)^2
 +(1-Br^2)^2\left(1-\frac{A^2}{4B}\right)\\
 &\ge B(1-Br^2)^2.
\end{align*}
Consequently, on the circle $|z|=r$,
\[
 |p(z)|\ge r\sqrt B(1-Br^2)=\frac{2}{3\sqrt3}>c_5.
\]
The last inequality is equivalent to $81\sqrt5>181$, which follows from $32805>32761$. Rouché's theorem on this circle completes the proof.
\end{proof}
Sharpness of the cubic bound follows from \eqref{eq:upper} with $N=3$. Explicitly, the polynomial \eqref{eq:PN} in this case is
\[
 P_3(z)=z+\frac2{\sqrt5}z^2+\frac{5-\sqrt5}{10}z^3.
\]
One can also check omission of $-c_5$ directly, without using univalence: with $B_*=(5-\sqrt5)/10$,
\[
 P_3(z)+c_5=B_*(z+1)\left(z^2+\sqrt5\,z+\frac{5-\sqrt5}{2}\right).
\]
The quadratic factor has discriminant $2\sqrt5-5<0$, and the product of its conjugate roots is $(5-\sqrt5)/2>1$. Their moduli therefore exceed one; the remaining root is $-1$. Thus none of the roots lies in $\D$.
\subsection{Completion of the real-coefficient part}
Propositions~\ref{prop:cover} and \ref{prop:cubic}, together with degrees $1,2$, give $r_{N,\mathrm{TR}}\ge c_{N+2}$ for every $N$. The reverse bounds were obtained using polynomials of degree exactly $N$: these are $z$, $z+z^2/2$, and $P_N$ for $N\ge3$. Since $\U_{N,\R}\subset\T_N$, we have $r_{N,\mathrm{TR}}=r_{N,\R}=c_{N+2}$. The same proof applies when the degree is required to be exactly $N$. Theorem~\ref{thm:tr} and the real part of Theorem~\ref{thm:main} are proved.
\section{Boundary geometry of the extremal polynomial}\label{sec:geometry}
To prove $r_{N,\C}<r_{N,\R}$, it suffices to construct a normalized univalent polynomial $Q$ of degree $N$ such that $|Q(-1)|<c_{N+2}$. We start from $P_N$. The difficulty is that its boundary has self-tangencies: an arbitrary small perturbation may produce self-intersections and thus destroy univalence. We therefore first identify all pairs of distinct boundary points with the same image and all points at which the derivative vanishes.
\subsection{Parametrization of the boundary curve}
Let $N\ge3$ and $P=P_N$ from \eqref{eq:PN}. In this section put
\[
 m=N+2,\quad h=\pi/m,\quad c=\cos(2h),\quad u=1-c,
 \qquad \gamma(t)=P(e^{it})=X(t)+iY(t).
\]
Since the coefficients are real, $P(e^{-it})=\overline{P(e^{it})}$. It suffices to start with the upper arc $0\le t\le\pi$; the lower arc is obtained by reflection. We use the boundary formula from \cite[formula~(3.3)]{dillies}:
\begin{equation}\label{eq:boundary}
 \begin{aligned}
 X(t)&=\frac{1}{2d(t)}+B(t)\sin(mt),\\
 Y(t)&=B(t)(1-\cos(mt)),\\
 d(t)&=\cos t-c,\qquad B(t)=\frac{u\cot(t/2)}{2m\,d(t)^2}.
 \end{aligned}
\end{equation}
The formula holds for $0<t<\pi$, with removable singularities at $t=2h$. For $t\ne2h$ we have $B(t)>0$, so $Y(t)\ge0$. At $2h$, the second-order zeros in the numerator and denominator cancel, yielding $Y(2h)>0$. Consequently all zeros of $Y$ in $(0,\pi)$ are of the form
\begin{equation}\label{eq:nodes}
 \theta_j=2jh,\qquad 2\le j\le J:=\left\lfloor\frac{m-1}{2}\right\rfloor.
\end{equation}
These are precisely the parameters where the upper and reflected lower arcs may touch. We must verify that there are no other repeated boundary values.
\begin{figure}[htbp]
 \centering\includegraphics[width=\linewidth]{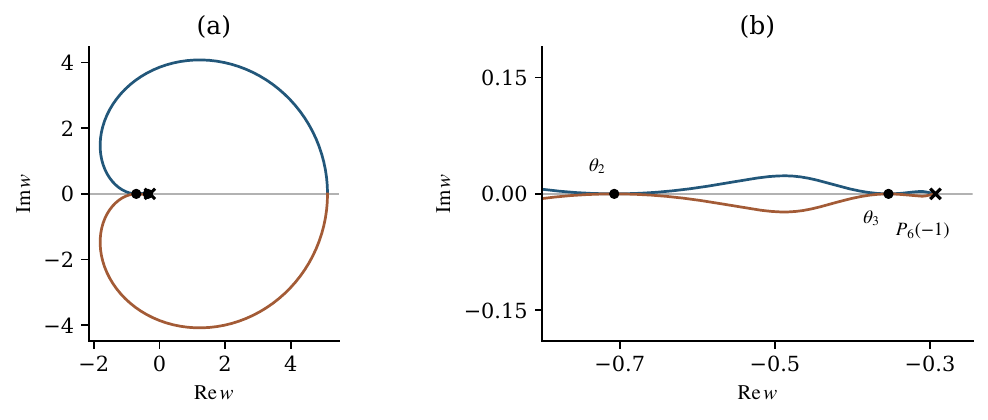}
 \caption{The boundary curve $P_6(e^{it})$: (a) full view, (b) enlarged neighborhood of the tangencies. The points $P_6(e^{i\theta_j})=P_6(e^{-i\theta_j})$ are labeled $\theta_j$; the cross marks the cusp $P_6(-1)$. The plot is obtained from \eqref{eq:PN} and is illustrative.}
\end{figure}
\begin{lemma}[Boundary geometry]\label{lem:geometry}
The upper arc $\gamma|_{[0,\pi]}$ is injective. Every pair of distinct points of the unit circle with the same image under $P$ consists of $e^{i\theta_j}$ and $e^{-i\theta_j}$, with $\theta_j$ given by \eqref{eq:nodes}. Moreover, $X'(\theta_j)>0$. The boundary parametrization is regular (its derivative is nonzero) everywhere, except at $z=-1$ when $N$ is even, where there is an ordinary cusp.
\end{lemma}
\begin{proof}
The proof has four steps. First we study the height $Y(t)$ on the initial arc $(0,4h)$, then the real coordinate $X(t)$ on the remaining arc $[4h,\pi]$. Their monotonicity will rule out self-intersections of the upper arc. Finally, we check regularity.
\paragraph{Step 1. The initial arc.}
We show that on $(0,4h)$ the function $Y$ is strictly positive, first strictly increases and then strictly decreases. Positivity already follows from \eqref{eq:boundary}. Since $P$ has real coefficients and degree $N$, the expression $Y(t)/\sin t$ is a polynomial in $\cos t$ of degree $N-1$. By \eqref{eq:boundary}, it has double zeros $\cos\theta_j$, $j=2,\ldots,J$. If $m$ is even, there is also a simple zero at $-1$: as $t\to\pi$, the factor $1-\cos(mt)$ has a second-order zero and $B(t)/\sin t$ tends to a positive constant. These zeros account for the full degree. Hence, for some $K_0>0$,
\begin{equation}\label{eq:factorY}
 Y(t)=K_0\sin t\,(1+\cos t)^\delta\prod_{j=2}^J(\cos t-\cos\theta_j)^2,
 \qquad \delta=\begin{cases}1,&m\text{ even},\\0,&m\text{ odd}.\end{cases}
\end{equation}
For $0<t<4h$, all factors are positive. Use the identities
\[
 \cos t-\cos(2jh)=2\sin(jh+t/2)\sin(jh-t/2),
 \qquad 1+\cos t=2\cos^2(t/2).
\]
The sine arguments lie in $(0,\pi)$, and $\cos(t/2)>0$. The logarithms of these factors are concave because $(\log\sin s)''=-1/\sin^2s<0$ and $(\log\cos s)''=-1/\cos^2s<0$ on the relevant intervals. Thus \eqref{eq:factorY} implies $(\log Y)''<0$ on $(0,4h)$. Since $Y(0)=Y(4h)=0$ and $Y>0$ between them, $Y$ has exactly one maximum. Before it $Y'>0$, and after it $Y'<0$.
\paragraph{Step 2. The remaining arc.}
We prove $X'(t)>0$ for $4h\le t<\pi$. Put
\[
 K=c-\cos t>0,\qquad g=\frac{u}{1-\cos t}.
\]
Then $d(t)=-K$ and $K=(1-\cos t)(1-g)$. The formula for $B(t)$ gives the two identities
\[
 \frac{B'}{B}=-\frac1{\sin t}-\frac{2\sin t}{K},
 \qquad \frac{2K^2mB}{\sin t}=g.
\]
Indeed, the first follows by logarithmic differentiation and the second from $\cot(t/2)/\sin t=1/(1-\cos t)$. Differentiate $X$ in \eqref{eq:boundary} and multiply by the positive factor $2K^2/\sin t$:
\begin{equation}\label{eq:Xprime}
 \frac{2K^2X'}{\sin t}=1+g\cos(mt)-\frac gm
 \left(\frac1{\sin t}+\frac{2\sin t}{K}\right)\sin(mt).
\end{equation}
Estimate the three terms after the constant separately. We have $\cos(mt)\ge-1$, $|\sin(mt)|\le m\sin t$ for $0<t<\pi$ (from the identity for $U_{m-1}$ or by induction), and $|\sin(mt)|\le1$. Also,
\[
 \frac{\sin t}{K}=\frac{\cot(t/2)}{1-g}\le\frac{2}{t(1-g)}.
\]
Since $mt\ge4\pi$, \eqref{eq:Xprime} yields
\[
 \frac{2K^2X'}{\sin t}\ge 1-2g-\frac{4g}{mt(1-g)}
 \ge1-2g-\frac{g}{\pi(1-g)}.
\]
It remains to check positivity of the last expression. The function $1-\cos t$ increases on $[4h,\pi]$, so
\[
 0<g\le\frac{1-\cos(2h)}{1-\cos(4h)}
 =\frac1{4\cos^2h}\le\frac{3-\sqrt5}{2}=:g_*.
\]
The last inequality follows from $m\ge5$. The function $1-2g-g/(3(1-g))$ decreases on $(0,1)$, and $\pi>3$. Therefore
\[
 1-2g-\frac{g}{\pi(1-g)}>1-2g_* -\frac{g_*}{3(1-g_*)}
 =\frac{5\sqrt5-11}{6}>0.
\]
Hence $X'>0$ on the entire remaining arc, in particular $X'(\theta_j)>0$.
\paragraph{Step 3. No self-intersections of the upper arc.}
Let $M$ be the greatest height of the remaining arc, $M=\max_{[4h,\pi]}Y$. We show that self-intersections are impossible both at heights $0\le y\le M$ and above them.
On $(2h,\pi)$, $B$ is strictly decreasing because its numerator decreases while $|d(t)|$ increases. Also, $B(h)\ge B(3h)$: the identity $\cos h+\cos3h=2c\cos h\le2c$ implies $d(h)\le-d(3h)$, while $\cot(h/2)>\cot(3h/2)$. Hence
\begin{equation}\label{eq:M}
 M\le2B(4h)<2B(3h)=Y(3h)\le Y(h).
\end{equation}
By concavity of $\log Y$, we have $Y(t)>M$ for $h\le t\le3h$. Take $0<y\le M$. By Step 1, on the initial arc there are exactly two parameters with $Y(t)=y$: one in $(0,h)$ and one in $(3h,4h)$.
On $(0,h)$, positivity of the coefficients $P(z)=\sum_j p_jz^j$ gives $X'(t)=-\sum_j jp_j\sin(jt)\le0$, since $0<jt<\pi$. Thus
\[
 X(t)\ge X(h)=\frac1{2d(h)}>0.
\]
On $(3h,4h)$, $\sin(mt)<0$. By \eqref{eq:boundary} and monotonicity of $1/(2d(t))$ for $t>2h$,
\[
 X(t)\le\frac1{2d(t)}<\frac1{2d(4h)}=X(4h).
\]
On the remaining arc, the real coordinates increase strictly from $X(4h)$ to $X(\pi)=-c_m<0$. Thus at any height $0<y\le M$, the two points of the initial arc lie strictly on opposite sides of the range of real coordinates of the remaining arc. No coincidence is possible. At $y=0$, the same follows from $X(0)>0$ and strict monotonicity of $X$ on $[4h,\pi]$.
Now consider a height $M<y<\max Y$. On the whole unit circle, exactly two parameters have images with imaginary part $y$ (the lower arc has nonpositive imaginary part). We must show that their images are distinct.
Let $\Omega=P(\D)$. It is a bounded connected open domain containing zero and points with imaginary part greater than $y$ (obtained by approaching the maximum of $Y$ from inside the disk). Thus the horizontal section $\Omega\cap\{\Ima w=y\}$ is nonempty. Each of its components is a bounded open interval with two distinct endpoints on $\partial\Omega$. Moreover, $\partial\Omega\subset P(\partial\D)$: a boundary point can be approximated by a sequence in $P(\D)$, and a limiting preimage cannot be in $\D$, by the open mapping theorem. Hence there are at least two distinct boundary values at this height. The two parameters found above must have distinct images. At the maximum height there is only one parameter.
This proves that the upper arc is simple. The lower arc is its reflection, so coincidences between upper and lower arcs are possible only when $Y=0$. Since the upper arc is injective, every pair of distinct preimages is of the form $e^{i\theta_j}$, $e^{-i\theta_j}$.
\paragraph{Step 4. Regularity and the cusp.}
On the initial arc $Y'$ vanishes only at the maximum, and on the remaining arc $X'>0$ for $t<\pi$. At the maximum of $Y$, the derivative $P'$ cannot vanish. Indeed, if $z_0=e^{it_0}$ corresponds to the maximum and $P'(z_0)=0$, then
\[
 P(z_0+\zeta)=P(z_0)+C\zeta^\ell+O(|\zeta|^{\ell+1}),
 \qquad C\ne0,\quad \ell\ge2.
\]
The directions $\zeta$ into the unit disk form an open angle of size $\pi$. Multiplying its argument by $\ell\ge2$ gives an angle of size at least $2\pi$. Thus one can choose an inward direction with $\Ima(C\zeta^\ell)>0$. For sufficiently small $|\zeta|$, this implies $\Ima P(z_0+\zeta)>\Ima P(z_0)$, contrary to the maximum principle for the harmonic function $\Ima P$ on $\D$.
At $1$, positivity of the coefficients gives $P'(1)>0$. It remains to check $-1$. For odd $m$, \eqref{eq:boundary} yields $Y(\pi-s)=\kappa s+O(s^3)$ with $\kappa>0$, so $P'(-1)=\kappa>0$. For even $m$, put $k=1+c$. The expansions as $s\to0$ are
\begin{align*}
 d(\pi-s)&=-k+\frac{s^2}{2}+O(s^4),\\
 B(\pi-s)&=\frac{u}{4mk^2}s+O(s^3),\\
 \sin(m(\pi-s))&=-ms+O(s^3),\\
 1-\cos(m(\pi-s))&=\frac{m^2}{2}s^2+O(s^4).
\end{align*}
Substitution into \eqref{eq:boundary} gives
\begin{equation}\label{eq:cusp}
 \begin{aligned}
 X(\pi-s)-X(\pi)&=-\alpha s^2+O(s^4),&\alpha&=\frac{1+u}{4k^2}>0,\\
 Y(\pi-s)&=\beta s^3+O(s^5),&\beta&=\frac{um}{8k^2}>0.
 \end{aligned}
\end{equation}
Thus $P'(-1)=0$, but the quadratic and cubic coefficient vectors of the local expansion are linearly independent over $\R$: one is real and the other imaginary. This is an ordinary cusp of type $(s^2,s^3)$. At all other points the boundary parametrization is regular.
\end{proof}
\section{Complex perturbation and strict inequality}\label{sec:perturb}
\subsection{Construction of the perturbation}
We continue with the notation of the preceding section. We seek a real polynomial $R$ of degree at most $N$ such that $R(0)=0$, $R'(0)=1$, and $R(-1)=0$. The first two conditions allow explicit normalization, while the last leaves the value at $-1$ unchanged before normalization. For even $N$, we also want $R'(-1)=0$ to preserve the critical point. Choose
\begin{equation}\label{eq:R}
 \lambda=\frac{N+2}{N-2},\qquad R(z)=z(1+z)^{N-2}(1+\lambda z).
\end{equation}
The choice of $\lambda$ is explained in the next subsection. For real $\varepsilon$, put
\begin{equation}\label{eq:FQ}
 F_\varepsilon(z)=P(z)+i\varepsilon R(z),\qquad
 Q_\varepsilon(z)=\frac{F_\varepsilon(z)}{1+i\varepsilon}.
\end{equation}
By the choice of $R$, we have $F_\varepsilon(0)=0$, $F'_\varepsilon(0)=1+i\varepsilon$, and $F_\varepsilon(-1)=P(-1)=-c_m$. Dividing by $1+i\varepsilon$ gives
\begin{equation}\label{eq:shrink}
 Q_\varepsilon(0)=0,\qquad Q'_\varepsilon(0)=1,\qquad
 |Q_\varepsilon(-1)|=\frac{c_m}{\sqrt{1+\varepsilon^2}}<c_m\quad(\varepsilon\ne0).
\end{equation}
Thus the modulus decreases precisely during normalization. The main task remains: to prove that $Q_\varepsilon$ is univalent for sufficiently small nonzero $\varepsilon$. Since multiplication by a nonzero constant does not affect univalence, we study $F_\varepsilon$.
\subsection{Choosing the direction of perturbation}
Write $R(e^{it})=a(t)+ib(t)$, with real $a,b$. Since $P$ and $R$ have real coefficients, the upper and lower perturbed arcs have the parametrizations
\begin{equation}\label{eq:arcs}
 \begin{aligned}
 F_\varepsilon(e^{it})&=X(t)-\varepsilon b(t)+i\bigl(Y(t)+\varepsilon a(t)\bigr),\\
 F_\varepsilon(e^{-it})&=X(t)+\varepsilon b(t)+i\bigl(-Y(t)+\varepsilon a(t)\bigr).
 \end{aligned}
\end{equation}
The term $\varepsilon b(t)$ shifts the two arcs horizontally in opposite directions, while $\varepsilon a(t)$ shifts them vertically. Near each tangency it suffices to arrange that $b$ and $a'$ have the same nonzero sign. The horizontal displacement then leads to strict vertical separation when comparing points with the same real coordinate.
\begin{lemma}[Direction at the tangencies]\label{lem:sign}
For each parameter $\theta=\theta_j$ in \eqref{eq:nodes}, we have
\begin{equation}\label{eq:sign}
 b(\theta)\ne0,\qquad \frac{a'(\theta)}{b(\theta)}=\tan^2\frac\theta2>0.
\end{equation}
\end{lemma}
\begin{proof}
From $1+e^{it}=2\cos(t/2)e^{it/2}$ and \eqref{eq:R} we obtain
\begin{equation}\label{eq:Rboundary}
 R(e^{it})=\varrho(t)e^{imt/2}(\lambda+e^{-it}),
 \qquad \varrho(t)=(2\cos(t/2))^{N-2}.
\end{equation}
At the tangency $\theta=2jh$, we have $e^{im\theta/2}=(-1)^j=:\sigma$, so
\[
 b(\theta)=-\sigma\varrho(\theta)\sin\theta\ne0.
\]
It is important to differentiate \eqref{eq:Rboundary} before substituting $t=\theta$. We obtain
\begin{align*}
 \frac{d}{dt}R(e^{it})&=e^{imt/2}\left[\varrho'(\lambda+e^{-it})
 +\frac{im}{2}\varrho(\lambda+e^{-it})-i\varrho e^{-it}\right],\\
 a'(\theta)&=\sigma\left[\varrho'(\theta)(\lambda+\cos\theta)
 +\frac N2\varrho(\theta)\sin\theta\right],\\
 \frac{\varrho'(t)}{\varrho(t)}&=-\frac{N-2}{2}\tan\frac t2.
\end{align*}
Dividing the expression for $a'(\theta)$ by $b(\theta)$ and using $\tan(\theta/2)/\sin\theta=1/(1+\cos\theta)$, we find
\[
 \frac{a'(\theta)}{b(\theta)}
 =\frac{(N-2)\lambda-N-2\cos\theta}{2(1+\cos\theta)}.
\]
This explains the choice $\lambda=(N+2)/(N-2)$: the numerator becomes $2(1-\cos\theta)$, and the ratio simplifies to $\tan^2(\theta/2)>0$ simultaneously at all tangencies.
\end{proof}
\subsection{Local separation of touching arcs}
\begin{lemma}[Separation by signs]\label{lem:separate}
For each $\theta_j$, there exist fixed neighborhoods of $e^{i\theta_j}$ and $e^{-i\theta_j}$ on the unit circle whose images under $F_\varepsilon$ are disjoint whenever $\varepsilon\ne0$.
\end{lemma}
\begin{proof}
By Lemmas~\ref{lem:geometry} and \ref{lem:sign}, on a sufficiently small interval $I$ around $\theta_j$ we have $X'>0$, while the functions $a'$ and $b$ are nonzero and have the same constant sign. Compare two points in \eqref{eq:arcs} with parameters $t_+,t_-\in I$. If their real parts differ, the points are distinct. Suppose therefore that their real parts agree. Then
\begin{equation}\label{eq:realcompare}
 X(t_+)-X(t_-)=\varepsilon\bigl(b(t_+)+b(t_-)\bigr).
\end{equation}
Since $b$ has a constant nonzero sign and $\varepsilon\ne0$, the right-hand side is nonzero. As $X$ is strictly increasing, $t_+-t_-$ has the sign of $\varepsilon b$. Since $a'$ has the same sign as $b$, the mean value theorem gives
\[
 \varepsilon\bigl(a(t_+)-a(t_-)\bigr)>0.
\]
The difference between the imaginary parts of the upper and lower points is therefore strictly positive:
\[
 Y(t_+)+Y(t_-)+\varepsilon\bigl(a(t_+)-a(t_-)\bigr)>0,
\]
since $Y\ge0$ on $[0,\pi]$. Thus points with equal real coordinates cannot have equal imaginary coordinates. There are no coincidences.
\end{proof}
\subsection{From local injectivity to simplicity of the entire boundary}
We have eliminated coincidences between neighborhoods of distinct boundary points with the same image under $P$. But a small perturbation could also create coincidences between nearby parameters. To rule these out, we show that local injectivity persists on fixed neighborhoods of all boundary points.
\begin{lemma}[Stability of local injectivity]\label{lem:local}
For every $\zeta\in\partial\D$ there are an open arc $V\subset\partial\D$ containing $\zeta$ and a number $\varepsilon_V>0$ such that the restriction $F_\varepsilon|_V$ is injective for $|\varepsilon|<\varepsilon_V$.
\end{lemma}
\begin{proof}
If $P'(\zeta)\ne0$, the derivative of the boundary parametrization $P(e^{it})$ is nonzero at the corresponding parameter. Hence at least one of its real and imaginary coordinates has a nonzero derivative. By continuity, this derivative retains its sign on a fixed arc for all sufficiently small $\varepsilon$. The corresponding coordinate is strictly monotone, giving injectivity.
By Lemma~\ref{lem:geometry}, the only possible exception is at $-1$ when $N\ge4$ is even. Here the factor $(1+z)^{N-2}$ in $R$ gives $R'(-1)=0$, so $F'_\varepsilon(-1)=0$. Use the local parameter $z=-e^{it}$ near $t=0$. The expansion has the form
\[
 F_\varepsilon(-e^{it})-F_\varepsilon(-1)=A_\varepsilon t^2+D_\varepsilon t^3+O(t^4).
\]
By \eqref{eq:cusp}, the complex numbers $A_0,D_0$, considered as vectors in $\R^2$, are linearly independent over $\R$. The coefficients depend continuously on $\varepsilon$, so independence persists for small $\varepsilon$. There is a unique real-linear functional $\ell_\varepsilon:\C\to\R$ specified by
\[
 \ell_\varepsilon(A_\varepsilon)=0,\qquad \ell_\varepsilon(D_\varepsilon)=1.
\]
It depends continuously on $\varepsilon$. In other words, we choose a linear coordinate in which the quadratic term disappears and the cubic term has coefficient $1$. In this coordinate,
\[
 \ell_\varepsilon\bigl(F_\varepsilon(-e^{it})-F_\varepsilon(-1)\bigr)=t^3+O(t^4).
\]
Because $F_\varepsilon(-e^{it})$ is analytic in $t$ and its coefficients depend continuously on $\varepsilon$, the remainder and its derivative are bounded uniformly for sufficiently small $|\varepsilon|$. Hence
\[
 \frac d{dt}\ell_\varepsilon\bigl(F_\varepsilon(-e^{it})-F_\varepsilon(-1)\bigr)
 =3t^2+O(t^3)>0\qquad(0<|t|<\delta)
\]
with a single $\delta>0$ for all such $\varepsilon$. The derivative can vanish only at $t=0$, and the function is strictly increasing on the entire interval $(-\delta,\delta)$. This gives injectivity on a fixed neighborhood of the cusp.
\end{proof}
\begin{proposition}[Simplicity of the perturbed boundary]\label{prop:jordan}
For each fixed $N\ge3$, there is an $\varepsilon_0(N)>0$ such that $F_\varepsilon|_{\partial\D}$ is injective whenever $0<|\varepsilon|<\varepsilon_0(N)$.
\end{proposition}
\begin{proof}
Suppose otherwise. Then there is a sequence of real nonzero $\varepsilon_k\to0$ and pairs of distinct points $z_k,w_k\in\partial\D$ such that
\[
 F_{\varepsilon_k}(z_k)=F_{\varepsilon_k}(w_k).
\]
By compactness of the circle, after passing to a subsequence we may assume $z_k\to z_*$ and $w_k\to w_*$. Uniform convergence $F_{\varepsilon_k}\to P$ on the circle implies $P(z_*)=P(w_*)$. There are two cases.
\begin{enumerate}
\item If $z_*=w_*$, then for sufficiently large $k$ both points lie in a single fixed arc from Lemma~\ref{lem:local}. That lemma excludes equality of their images for small $\varepsilon_k$.
\item If $z_*\ne w_*$, then by Lemma~\ref{lem:geometry} they form one of the pairs $e^{\pm i\theta_j}$. For large $k$, the points $z_k,w_k$ belong to the corresponding fixed neighborhoods in Lemma~\ref{lem:separate}. This lemma also rules out equality of images.
\end{enumerate}
Both cases are impossible. Hence for all sufficiently small nonzero $\varepsilon$, the boundary curve $F_\varepsilon(\partial\D)$ is simple.
\end{proof}
\subsection{Univalence and completion of the proof}
Choose $0<|\varepsilon|<\varepsilon_0(N)$. By Proposition~\ref{prop:jordan}, the curve $F_\varepsilon(\partial\D)$ is a Jordan curve. Multiplication by the nonzero number $(1+i\varepsilon)^{-1}$ shows that $Q_\varepsilon(\partial\D)$ is also a Jordan curve. We explain why this implies univalence in the open disk.
Denote this curve by $\mathcal C$. By the Jordan curve theorem it divides the plane into a bounded interior and an unbounded exterior. For any point $w\notin\mathcal C$, the argument principle states that the number of roots of $Q_\varepsilon(z)=w$ in $\D$ (counted with multiplicity) equals the index of the curve $\mathcal C$ about $w$:
\[
 \frac1{2\pi i}\int_{|z|=1}\frac{Q'_\varepsilon(z)}{Q_\varepsilon(z)-w}\,dz
 =\operatorname{Ind}(\mathcal C,w).
\]
In the exterior the index is zero, while in the interior it is $1$ or $-1$. The number of roots cannot be negative, so the interior index equals $1$. Thus exterior points have no preimages in $\D$, and interior points have exactly one. Moreover, no point of the curve belongs to $Q_\varepsilon(\D)$: by the open mapping theorem a neighborhood of it would then be contained in the image, yet every such neighborhood contains exterior points. Hence $Q_\varepsilon$ is univalent in $\D$ and omits $Q_\varepsilon(-1)$.
Finally, by \eqref{eq:shrink} and the real-coefficient part of Theorem~\ref{thm:main} already proved,
\[
 r_{N,\C}\le\rho(Q_\varepsilon)\le |Q_\varepsilon(-1)|
 =\frac{c_{N+2}}{\sqrt{1+\varepsilon^2}}<c_{N+2}=r_{N,\R}.
\]
The leading coefficient of $F_\varepsilon$ is $p_N+i\varepsilon\lambda$, where $p_N>0$ is the leading coefficient of $P_N$. It does not vanish for real $\varepsilon$, so the constructed example has degree exactly $N$. Thus strict inequality is also proved for the class of polynomials of degree exactly $N$. This completes the proof of Theorem~\ref{thm:main}.

\end{document}